\documentclass[12pt]{article}

\usepackage{latexsym}
\usepackage{amssymb}
\usepackage{amsthm}
\usepackage{enumerate}
\usepackage{mathtools}
\usepackage{xcolor}

\usepackage[colorlinks=true,linkcolor=red!50!black,citecolor=green!50!black,urlcolor=blue!50!black]{hyperref}
\usepackage[capitalise]{cleveref}

\DeclareMathOperator{\Aut}{Aut}
\DeclareMathOperator{\cs}{cs}
\DeclareMathOperator{\Inndiag}{Inndiag}
\DeclareMathOperator{\lc}{lc}
\DeclareMathOperator{\lcm}{lcm}
\DeclareMathOperator{\Syl}{Syl}

\DeclareMathOperator{\PGL}{PGL}
\DeclareMathOperator{\PSL}{PSL}
\DeclareMathOperator{\PGammaL}{P\Gamma L}

\DeclarePairedDelimiter{\abs}{\lvert}{\rvert}
\DeclarePairedDelimiter{\gen}{\langle}{\rangle}

\begin{document}
\newtheorem{theorem}{Theorem}
\newtheorem*{theorem*}{Theorem}
\newtheorem{lemma}{Lemma}
\newtheorem{proposition}{Proposition}
\newtheorem*{proposition*}{Proposition}
\newtheorem{corollary}{Corollary}
\newtheorem*{definition}{Definition}
\newtheorem*{questions*}{Questions}
\newtheorem*{question*}{Question}
\newtheorem{question}{Question}
\newtheorem{conjecture}{Conjecture}
\newtheorem{example}{Example}[section]
\newcommand{\F}{\ensuremath{\mathbb F}}
\newcommand{\N}{\mathcal N}
\newcommand{\R}{\mathcal R}

\title{Groups of full index revisited}
\author{Alan R. Camina, Rachel D. Camina, Mark L. Lewis,\\ Iris Gilabert \& Jack Saunders}
\date {}
\maketitle

\begin{abstract}

A finite group is said to be of full index if its order is equal to the least common multiple of its conjugacy class sizes. We continue the investigation into
full index groups started by the first two authors. In particular we exhibit an extension of an extraspecial $p$-group with trivial centre that is not of full index, thus answering 
two questions posed previously. We also consider almost simple groups. 
\medskip


\end{abstract}

\section{Introduction}

Let $\cs(G)$ denote the set of conjugacy class sizes of a finite group $G$ and let $\lc(G)$ denote the least common multiple of $\cs(G)$.
In \cite{C&C} the first two authors began an investigation into when $\lc(G)$ is equal to the order of $G$, and when it is not. To this end the
following definitions were introduced. We use standard notation and denote the conjugacy class of $x$ in $G$ by $x^G$ and the centraliser of $x$ in $G$
by $C_G(x)$. Note $\abs{x^G} = \abs{G: C_G(x)}$ is often called the index of $x$ in $G$.

\begin{definition} \hfill \vspace{-\topsep}
  \begin{enumerate}[i)]
    \item A group $G$ has \emph{full index} if $\abs{G} = \lc(G) = \lcm\{ \abs{x^G} : x \in G \}$.
    \item Let $G$ be a group without centre. We say a prime $q$ is \emph{quasi-central} in $G$ if $q$ divides $\abs{C_G(x)}$ for all $x \in G$.
  \end{enumerate}
\end{definition}

For a group to be of full index it must be centre-free, but this is not a sufficient condition, see \cite[Example 2.2]{C&C}. However, $G$ is of full index if
and only if each prime divisor of $|G|$ is not quasi-central. The following questions were 
posed in \cite{C&C}.

\begin{questions*} \hfill \vspace{-\topsep}
  \begin{enumerate}[(a)]
    \item \cite[Question 2.5]{C&C} Does there exist a group of odd order with trivial centre that does not have full index?
    \item \cite[Question 4.2]{C&C} Let $G$ be a supersoluble group with trivial centre. Does $G$ have full index?
    \item \cite[Question 4.3]{C&C}  If $G$ is a group with trivial centre how big can $\frac{|G|}{\rm lc(G)}$ be? 
  \end{enumerate}
 \end{questions*}

The motivation behind the first two questions was the thought that to be centre-free, of odd order and not of full index would be rare. 
(Although it should be noted that
if a group $H$ is not of full index then neither is $H \times K$ for any finite group $K$, see Section 2.) 
Indeed a check of the Small Groups Library in GAP \cite{GAP4} of all groups of odd order $< 4000$ gives just two examples SmallGroup (1029,13) and (1029,14). These examples are extensions of extraspecial $p$-groups and answer questions (a) and (b) above. In particular, the answer to (a) is yes, and the answer to (b) is not necessarily. Furthermore, these groups aid in answering (c). In Section 2 it is shown that, using direct products, $\frac{|G|}{\rm lc(G)}$ can be any positive
integer.

In \cite[Proposition 4.1]{C&C} it is proved that $Z$-groups, that is groups with cyclic Sylow subgroups, which have trivial centre are of full index. As $Z$-groups are metacyclic, see \cite[Theorem 9.4.3]{hall}, we were led to investigate metacyclic groups more generally. A split metacyclic group can be presented 
as follows
$$G(m,n,k) = \gen{a,b : a^m = 1 = b^n, a^b = bab^{-1} = a^k } \;\;\; (m,n, k \in {\mathbb Z}^+)$$
with $k^n \equiv 1 \bmod m$. We consider the three isomorphism types of metacyclic groups 
$G(301, 21, k)$ with trivial centre and see that two of these are not of full index and one is.
 As metacyclic groups are supersoluble these examples also 
 answer both questions above. 
In Section 3 we give conditions on the parameters $m,n$ and $k$ to determine when a prime divisor $q$ of $mn$ is not quasi-central. Consequently, to determine
whether the group is of full index.

In \cite[Theorem 3.5]{C&C} it is shown that nonabelian simple groups are of full index. It is also shown that  symmetric groups of degree at least 3 are of 
full index, see \cite[Example 3.1]{C&C}.
It is tempting to think almost simple groups are also of full index and indeed a check, using GAP \cite{GAP4} and the Atlas \cite{atlas}, confirms that if the socle of an almost simple group
is sporadic then the almost simple group is of full index.
However, the almost simple group $\PGammaL_2(9)$, which has socle $A_6 \cong \PSL_2(9)$, is not of full index, 2 is a quasi-central prime. In Section 4 we
establish exactly when an almost simple group with socle $\PSL_2(q)$ is of full index. We also conjecture that an almost simple group is either of full index or 2
is the only quasi-central prime. This is open for an almost simple group, $G$, whose socle, $S$, is of Lie type and not isomorphic to $\PSL_2(q)$, unless
$G \leq \Inndiag (S)$ when $G$ is known to be of full index.

\section {Extensions}

Consideration of the Small Groups Library in GAP \cite{GAP4}, yields that the smallest groups to be centre-free and not of full index are $C_9 \rtimes C_6$ and 
$(C_3 \times C_3) \rtimes C_6$. The smallest odd order groups that are centre-free and not of full index have order $1029 = 3. 7^3$ and are extensions of extraspecial $p$-groups. Extraspecial $p$-groups have order $p^{2n+1}$ and for each $n$ there are two isomorphism types. For $p$ odd one isomorphism type is of exponent $p$ and one is of exponent $p^2$. By  \cite[Corollary 1]{winter}, if $p$ is odd, an extension of an extraspecial $p$-group of exponent $p^2$ is not of full index. However, as the next example illustrates,  if $P$ is an extraspecial $p$-group of exponent $p$ it has extensions which are of full index and extensions which are not.

\begin{example} 
Let $p$ be an odd prime and $P$ be an extraspecial $p$-group of order $p^{2n+1}$ and exponent $p$. We write $P = \langle x_1, x_2, \ldots, x_{2n-1}, x_{2n} \rangle$ with $x_i^p =1$ and $[x_{2i-1}, x_{2i}] = z$, where $z$ is central and also of order $p$, and all other commutators are trivial.

(a) There exists an automorphism $\theta$ of $P$ of order $p-1$, such that $p$ is quasi-central in $P\langle \theta \rangle$ and $\frac{|P \langle \theta \rangle|}{\lc (P \langle \theta \rangle)}=p^n$.

By \cite[3B]{winter} there
exists an automorphism $\theta$ of $P$ that acts as follows: $\theta(x_{2i-1}) = x_{2i-1}^m$, $\theta(x_{2i}) = x_{2i}$ and $\theta(z) = z^m$ where
$0 < m <p$ is a primitive root mod $p$. Then $P \langle \theta \rangle$ is centre-free. The conjugacy class in $P\langle \theta \rangle$ of $z$ is of size $p-1$ and that of $\theta$ is of size $p^{n+1}$. Further, we claim there is no element in $P \langle \theta \rangle$ with conjugacy class size divisible by $p^{n+2}$. It follows that $P\langle \theta \rangle$ is not of full index as $\lc (P \langle \theta \rangle)=|P \langle \theta \rangle|/p^n$ and $p$ is quasi-central.

(b) There exists an automorphism $\Psi$ of $P$ such that $P \langle \Psi \rangle$ is of full index.

Let $\Psi(x_1) = x_1^m$, $\Psi (x_2) = x_2^m$ and $\Psi (z) = z^{m^2}$. Then $\Psi$ is an autormorphism of $P$. The group $P \langle \Psi \rangle$ 
 is centre-free and $\Psi$ has conjugacy class size $p^{2n+1}$. It follows that $P \langle \Psi \rangle$ is of full index.
\end{example}

In the group $(S_3 \times S_3)\rtimes C_2$, of order $72$ and trivial centre, the least common multiple of the conjugacy class sizes is $36$. On the other hand, if $p$ is an odd prime and $P$ is an extraspecial $p$-group of order $p^3$ and exponent $p$, then the extension $P\langle \theta \rangle$ constructed above satisfies $\lc(P\langle \theta \rangle)=|P\langle \theta \rangle|/p$. All these yield an example of a group $G$ such that $|G|/\lc (G)=q$, for any prime $q$.

Suppose now $H$ and $K$ are two groups such that $|H|/\lc(H)=n$ and $|K|/\lc(K)=m$, for some integers $n$ and $m$. Since the set of conjugacy class sizes in $G=H \times K$ is the set of all products of an $H$-conjugacy class size and a $K$-conjugacy class size, we have that $\lc(G)=\lc(H) \lc(K)$. That is, $|G|/\lc(G)=nm$. Using this fact, it is then possible to construct centre-free groups $G$ such that $|G|/\lc(G)$ is any desired integer. This answers, in a way, Question 4.3 from \cite{C&C}.

The following lemma explains the connection between Examples 3.3 and 3.4 in
the next section. For a prime $p$ and a group $G$ we denote the maximal power of $p$ to divide $|G|$ by $|G|_p$.

\begin{lemma}
Let $N$ be a normal subgroup of $G$ and $p$ a prime divisor of $|G|$. Suppose $N$ is of full index and $G$ is centre-free.\\
(a) If $|G/N|$ is coprime to $p$, then $p$ is not quasi-central.\\
(b) If $G/N$ is cyclic and $p$ is coprime to $|N|$, then $p$ is not quasi-central.
\end{lemma}
\begin{proof} 
(a) As $N$ has full index, there exists $x \in N$ such that 
$|G|_p = |N|_p$ divides $|x^N|$ which divides $|x^G|$.\\
(b) As the Sylow $p$-subgroup of $G$ is cyclic, it follows from \cite[Proposition 4.1]{C&C} that $p$ is not quasi-central.
\end{proof}

The following lemma shows that non-split extensions of degree $p$ preserve the property of having full index. This does not extend to non-split extensions of
degree greater than $p$ as demonstrated by $\PGammaL_2(9)$.

\begin{lemma} \label{nonsplit}
  Suppose $\abs{G:N}=p$ and $G$ is a non-split extension over $N$. If $N$ is of full index then so is $G$.
\end{lemma}

\begin{proof}
  Suppose, for a contradiction, that $G$ is not of full index. Then there is a prime, say $q$, so that $q$ is quasi-central. So there exists $x \in N$
  so that $C_N(x)$ is a $q'$-group but $C_G(x)$ has order divisible by $q$. So $|C_G(x): C_N(x)| = q$. It follows that $q=p$ and that there is 
  $y \in G \setminus N$ with $y^p=1$. That is, that the extension is split, a contradiction.
\end{proof}

As noted, to be of full index a group must be centre-free. We relax this condition in the following definition.

\noindent{\bf Definition.} We say $G$ is of {\it almost full index} if ${\rm lc} (G) = |G/Z(G)|$.

\begin{proposition} $G$ is of almost full index if and only if $G/Z(G)$ is of full index.\end{proposition}
\begin{proof} Let $Z = Z(G)$. Suppose $G/Z$ is of full index, so ${\rm lcm}(|(xZ)^{G/Z}|) = |G/Z|$.  As $|(xZ)^{G/Z}|$ divides $|x^G|$ it follows that
${\rm lcm} (|x^G|) = |G/Z|$ and thus $G$ is of almost full index.

Now suppose $G$ is of almost full index. Let $p$ be a prime and $p^{\alpha}$ the highest power of $p$ to divide $|G/Z|$. So there exists $x \in G$ with
$p^{\alpha}$ dividing $|x^G|$. Thus $C_G(x) \cap P \leq Z(G)$ for any Sylow $p$-subgroup $P$. In particular we can assume $x$ is a $p'$-element.
Now suppose $gZ \in C_{G/Z}(xZ)$ but $g \notin C_G(x)$. Then there exists $1 \neq z \in Z$ such that $x^g = xz$. As $o(x^g) = o(x)$ it follows that
$o(z)$ divides $o(x)$. Also as $x^{g^k} = xz^k$ it follows that the order of $gZ$ divides the order of $z$ and is thus $p'$. Thus $p^{\alpha}$ divides
$|(xZ)^{G/Z}|$, as required.
\end{proof}

As nonabelian simple groups are of full index, \cite[Theorem 3.5]{C&C}, it follows that quasi-simple groups are of almost full index.

\section{Metacyclic groups}

The presentation of a finite metacyclic group is well understood, see \cite[Lemma 2.1]{hempel}. We consider 
metacyclic groups with trivial centre. Such metacyclic groups are split, a finite split metacyclic group can be presented as follows
$$G(m,n,k) = \gen{a,b : a^m = 1 = b^n, a^b = bab^{-1} = a^k } \;\;\; (m,n, k \in {\mathbb Z}^+)$$
with $k^n \equiv 1 \bmod m$ (this implies $(m,k)=1$). For $G(m,n,k)$ to have trivial centre we additionally require 
$(m, k-1) =1$ and $n = {\rm ind}_m(k)$, the smallest positive integer for which $k^n \equiv 1 \bmod m$, see \cite{dewolf}. These conditions force $m$ to be odd.
 It is worth noting that 
$G(m,n,k) \cong G(m,n,k')$  can happen for some $k \neq k'$, in particular, if $\langle k' \rangle = \langle k \rangle$ as a subgroup of the 
multiplicative group of integers modulo $m$, \cite[Lemma 7]{baj}. On the other hand, as $G(m,n,k)$ is split it follows that $m$ and $n$ are well-defined.

If $(m,n)=1$ then $G$ is a $Z$-group. Thus if $(m,n)=1$ and $G(m,n,k)$ has trivial centre then $G(m,n,k)$ is of full index by \cite[Proposition 4.1]{C&C}. However, if $(m,n) \neq 1$
the full index property is dependent on $k$ as the following examples indicate.
The examples have been analysed using GAP \cite{GAP4}. The first three all have order $6321$, they represent the three isomorphism types of metacyclic groups with trivial centre of type $G(301, 21, k)$. The first two provide examples of odd order groups with trivial centre that do not have full index
and thus answer Questions  2.5 and 4.2 from \cite{C&C}.

\begin{example} 
Consider $G = G(301, 21, 9) = \gen{a, b: a^ {301} = 1 = b^{21}, a^b = a^9}$. The conjugacy class sizes were calculated:
$\cs(G) = \{1,3,21,43,129,301\}$. As no conjugacy class size is divisible by 49 it follows that $G$ does not have full index. This is number $10$ in the list of groups of order $6321$.
\end{example}

\begin{example}
Consider $G = G(301, 21,23)$. Its conjugacy class sizes are $\cs(G) = \{1,3,21,43,129,301\}$ and thus $G$ is not of full index. This is number $11$ in the list of groups of order $6321$.
\end{example}

\begin{example}
However, $G(301, 21, 4)$, the third isomorphism type of metacyclic groups of order $6321$, and number $12$ in the list of groups of order $6321$, 
does have full index.
 This can be seen by a direct
check, its  conjugacy class sizes are $\cs(G) = \{1,3, 7, 21,43,49,129,301\}$ or by noting that it is a direct product of groups of full index, namely
$G(43,7,4)$ and $G(7,3,4)$. That these subgroups have full index follows from \cite[Proposition 4.1]{C&C}, and that the property of having full index is
preserved under direct products is \cite[Proposition 3.4(i)]{C&C}. 
\end{example}

The next two examples demonstrate how full index groups can be extended and yet retain their full index property.  
\begin{example}
Consider $G = G(301, 42, 2)$. Its conjugacy class sizes are $\cs(G) = \{1,3,7,14,42,43,98, 129,301\}$, thus $G$ is of full index. 
This is number $41$ in the list of groups of order $12642$. It has a normal subgroup of index 2 isomorphic to Example 3.3.
\end{example}

The final example has a normal subgroup of order 127 such that the quotient is isomorphic to Example 3.4.
\begin{example}
Consider $G=G(38227, 42, 2)$. $G$ has trivial centre and the only prime to divide both $38227$ and $42$ is $7$. Further, as $G$ has a quotient group
isomorphic to $G(301, 42, 2)$ which is of full index it follows that there exists $x \in G$ such that $49$ divides $|x^G|$. Now apply Lemma \ref{three}(v)
to see that $G$ is of full index.
\end{example}

We now analyse when a metacyclic group without centre is of full index. In particular we identify when a prime is quasi-central.
We start with a well known lemma that holds for all finite metacyclic groups but is included for ease of reference. We are using the convention that $a^b = bab^{-1}$ and $[a,b] = ab a^{-1}b^{-1}$.

\begin{lemma}\label{facts}
Let $G = G(m,n,k)$ and $x,y,s$ and $t$ be positive integers.\\
(i) $(a^x b^y)^s = a^{x(1+k^y + k^{2y} + \cdots + k^{(s-1)y})}b^{ys}$\\
(ii) $[a^xb^y, a^sb^t] = a^{s(k^y-1) - x(k^t-1)}$.
\end{lemma}
\begin{proof} (i) As $a^b = a^k$ we have $ba = a^kb$. Thus $b^ya^x = a^{xk^y}b^y$ and (i) follows.\\
(ii) We again use that $b^ya^x = a^{xk^y}b^y$,
 \begin{eqnarray*} [a^xb^y, a^sb^t] & = & a^xb^ya^sb^t b^{-y}a^{-x}b^{-t}a^{-s}\\
                          & = & a^x a^{sk^y} a^{-xk^t} a^{-s}\\
                           & = & a^{s(k^y-1) - x(k^t-1)}.
\end{eqnarray*}  
\end{proof}

We introduce some notation. For positive integers $x$ and $y$ we denote the greatest common divisor of
$x$ and $y$ by $(x,y)$ and the least common multiple of $x$ and $y$ by ${\rm lcm}\{x,y\}$. The following lemma begins our investigation into quasi-central primes in metacyclic groups.

\begin{lemma}\label{three} Let $G=G(m,n,k)$.\\
(i) An element of $G$ is uniquely represented as $a^xb^y$ with $0 \leq x < m$ and $0 \leq y < n$.\\
(ii) The order of $a^xb^y$ is divisible by $n/(n,y)$ if $y \neq 0$.\\
(iii) $a^s b^t \in C_G(a^x b^y)$ if and only if $s(k^y-1) - x(k^t-1) \equiv 0 \bmod m$.\\
(iv) If $G$ has trivial centre then $C_G(b) = \langle b \rangle$ and $C_G(a) = \langle a \rangle$.\\
(v) Suppose $G$ has trivial centre. Let $q$ be a prime that divides  $|G|$ but does not divide $(m,n)$. Then $q$ is not quasi-central.
\end{lemma}
\begin{proof} (i) follows from the fact that $G$ is split, that is since $\langle a \rangle \cap \langle b \rangle =1$.\\
(ii) We show that the order of $b^y$ divides the order of $a^xb^y$.  As the order of $b^y$ is $n/(n,y)$ the result follows. 
Suppose $(a^xb^y)^s =1$ then $a^{x(1+k^y + k^{2y} + \cdots + k^{(s-1)y})}b^{ys}=1$ by Lemma \ref{facts}(i).
As $G$ is split it follows that $b^{ys}=1$ and (ii) follows.\\
(iii) follows directly from Lemma \ref{facts}(ii).\\
(iv) If $1 \neq a^x \in C_G(b)$ then $a^x$ is central, a contradiction. Likewise for $C_G(a)$.\\
(v) Suppose $q |n$. Then $q \not | m = |\langle a \rangle | = |C_G(a)|$ by (iv). So $q$ is not quasi-central. Similarly, if
$q | m$ then $q \not | n = |\langle b \rangle | = |C_G(b)|$.\end{proof}

Unsurprisingly for a metacyclic group $G = G(m,n,k)$ the number theoretic properties of $k$ are critical in determining the algebraic structure of $G$. This is
illustrated in the following result which describes when a prime is not quasi-central in a metacyclic group with trivial centre.
We denote the maximal $q$-power that divides an integer $z$ by $|z|_q$.

\begin{proposition}  Suppose $G = G(m,n,k)$ is a metacyclic group with trivial centre and $q$ is a prime dividing $(m,n)$. Then there exists an element $x$ of
$G$ whose centraliser $C_G(x)$ has order coprime to $q$
 if and only if there exists a divisor $n'$ of $n$ such that (i) $|n|_q$ divides $n'$, (ii) $k^{n'} -1$ is coprime to $q$ and (iii) $(k^{n'/q}-1, m)$ strictly
divides $(k^{n'} -1, m)$. 
\end{proposition}
\begin{proof} First suppose there exists an element $a^xb^y$ whose centraliser has order coprime to $q$. We will show that $n' = (n,y)$ satisfies the conditions of the proposition.

Note that $0 < x < m$ and $0 < y < n$ by Lemma \ref{three}(iv). Also as $a^xb^y$  has order coprime to $q$ it follows that $|n|_q$ divides $y$ by Lemma \ref{three}(ii). Furthermore, as the order of $a^{m/q}$ is $q$, we must have that $a^{m/q}$ does not lie in the centraliser of $a^xb^y$ and so $[a^x b^y, a^{m/q}]= a^{(m/q)(k^y-1)} \neq 1$. Thus $q$ does not divide
$k^y-1$. As $k^{y/q} -1$ divides  $k^y-1$ it follows that $(k^{y/q} -1, m)$ divides  $(k^y -1, m)$. 
Suppose $(k^{y/q} -1, m) = (k^y-1,m)$. Then $k^{y/q}-1$ and $k^y-1$ generate the same cyclic subgroup of ${\mathbb Z}/m{\mathbb Z}$ and thus there exists
invertible $\alpha$ such that  
 $(k^{y/q}-1) \equiv \alpha (k^y-1) \bmod m$.  Now 
$[a^x b^y, a^{\alpha x}b^{y/q}]= a^{\alpha x(k^y-1) - x (k^{y/q}-1)} = 1$ and so $a^{\alpha x}b^{y/q}$ lies in the centraliser of $a^xb^y$. But $q$ divides the order of $a^{\alpha x} b^{y/q}$, by Lemma \ref{three}(ii), a contradiction.
Thus it must be that $(k^{y/q} -1, m)$ strictly divides $(k^y-1, m)$. 

Now consider $n' = (n,y)$. Clearly $|n|_q$ divides $n'$ and as $n'$ divides $y$ it follows that
$k^{n'}-1$ divides $k^y -1$ and thus $k^{n'}-1$ is coprime to $q$.  
We show $(k^{n'} -1, m) = (k^y-1, m)$. As $n'$ divides $y$ it follows that 
 $(k^{n'} -1, m)$ divides $(k^y -1, m)$. Suppose $(k^y -1, m) = m'$ then $k^y \equiv 1 \bmod m'$, but also $k^n \equiv 1 \bmod m'$ and thus,
by B\'ezout's Theorem, $k^{n'} \equiv 1 \bmod m'$, that is $(k^y-1, m)$ divides $(k^{n'} -1, m)$ as required. Similarly, 
 $(k^{n'/q} -1, m) = (k^{y/q}-1, m)$ as $n'/q = (n, y/q)$ . Thus $n'$ satisfies the required conditions.

 Now suppose such an $n'$ exists. Let $\hat{m} = (k^{n'}-1, m)$ and $\hat{m}'$ be minimal such that
$\hat{m}$ divides $\hat{m}'$ and $(m/\hat{m}', \hat{m}')=1$. Note that this implies $\hat{m}'$ is also coprime to $q$ and $m/\hat{m}' \neq 1$.
Consider the centraliser of the element
 $a^{m/{\hat{m}'}} b^{n'}$.
Suppose $$[a^{m/\hat{m}'}b^{n'}, a^s b^t] = a^{s(k^{n'}-1) - (m/\hat{m}')(k^t-1)} =1.$$
So $s(k^{n'}-1) - (m/\hat{m}')(k^t-1) \equiv 0 \bmod m$. 
As  $(\hat{m}, m/\hat{m}')=1$, it follows that $m/\hat{m}'$ divides $s$ and  $\hat{m}| k^t-1$.
Thus $k^t \equiv 1 \equiv k^{n'} \bmod \hat{m}$ and so, by B\'ezout's Theorem, $k^{(n',t)} \equiv 1 \bmod \hat{m}$, that is
$\hat{m} | k^{(t, n')} -1$. If $|n|_q$ does not divide $t$ then $\hat{m} | k^{n'/q}-1$, a contradiction.
So, if $a^sb^t \in C_G(a^{m/\hat{m'}}b^{n'})$, then
$$(a^sb^t)^{(n/t)\hat{m}'} = a^{s(1 + k^t + \cdots + k^{t(\frac{n}{t} - 1)})\hat{m}'} = 1.$$
That is the order of $a^s b^t$ divides $(n/t)\hat{m}'$ which is coprime to $q$, as required.
\end{proof}

\noindent{\bf Remarks.} (a) In light of the previous proposition we consider Examples 3.1 - 3.5. As $(m,n)=7$ in each case we just need to consider the prime 7.
In each case we consider $(k^{n'}-1, m)$ for possible divisors $n'$ of $n$ which are divisible by 7. As
$n'$ must be a proper divisor of $n$ there are limited choices for $n'$.

In Example 3.1, $(9^7 -1, 301)=1$ and in Example 3.2, 
$(23^{7} -1, 301) =1$ so condition (iii) of the previous proposition cannot be met, so both of these groups are not of full index. Whereas in
 Example 3.3, $(4^7 -1, 301) =43 > (4-1, 301) =1$, so setting $n'=7$ yields that 7 is not quasi-central and thus this group is of full index. Similarly, in
 Example 3.4,
 $(2^{14}-1, 301) = 43 > (2^2 -1, 301)=1$ and in Example 3.5 
$(2^{14} -1, 38227) = 5461$ which is greater than  
 $(2^2 -1, 38227) =1$, 
so both these groups are of full index.\\[1ex]
(b) It follows from the proposition that if either $m$ or $n$ is a prime power and $(m,n) \neq 1$ then $G$ is not of full index as the prime dividing both $m$ and $n$ must be quasi-central. Indeed if $n$ is a prime power then $G$ has a non-trivial centre.

\section{Almost simple groups}

As noted in the Introduction the almost simple group $\PGammaL_2(9)$, which has socle $A_6 \cong \PSL_2(9)$, is not of full index, 2 is a quasi-central prime. The following result generalises this observation.

\begin{proposition} \label{PSL2FullIndex}
  Let \(q = p^a \geq 5\) be a prime power and \(G\) an almost simple group with socle \(T \cong \PSL_2(q)\). Then, no odd prime is quasi-central. 
Furthermore, $G$ has full index as long as $G$ does not satisfy all of the following three conditions (i) \(q\) is odd, (ii) \(\PGL_2(q) < G\) and (iii) \(G\) contains a field automorphism of even order.
\end{proposition}

\begin{proof}
  Let \(\widehat T \coloneqq \PGL_2(q)\) with \(g_{\pm} \in \widehat T\) elements of respective orders \(q \pm 1\). Note that \(g_{\pm}^2 \in T\). Observe that \(C_{\Aut T}(g_{\pm}) \cong \gen{g_{\pm}} \leq \widehat T\) as a field automorphism does not centralise a torus (\emph{i.e.} a full cyclic group of order \(q \pm 1\)). 

First suppose $q$ is even. In this case $g_{\pm} \in T \leq G$. Thus any quasi-central prime must divide both \(q-1\) and \(q+1\), and thus such a prime must be 2. However as $q$ is even \(q \pm 1\) are both odd, so no such prime exists and \(G\) is of full index. 

Now suppose $q$ is odd. First consider the case when $G$ does not contain $\widehat{T}$ and consider the centralisers of $g^2_{\pm}$. When $q \neq 5$ we claim these centralisers have orders $\frac{q \pm 1}{2}$. As these orders are coprime the group is of full index. For $q=5$ it can be checked that $\PGL_2(5)$, which is the automorphism group of $\PSL_2(5)$, is of full index. Now suppose $G$ contains $\widehat{T}$. Then, as before, the centralisers of $g_{\pm}$ have respective orders $q \pm 1$ and thus no odd prime is quasi-central.

Now, let \(h \in T\) have order \(p\). Clearly \(h\) is conjugate into some subfield subgroup \(\PSL_2(p) \leq T\) and so in particular we have that \(C_{\Aut T}(h) = Q \rtimes \gen{\alpha}\) for \(\alpha\) a Frobenius automorphism (field automorphism of order \(a\)) of \(T\) and \(h \in Q \in \Syl_p(T)\). If \(G\) does not contain a field automorphism of even order, then the centraliser of \(h\) has odd order and so \(G\) is full index.
\end{proof} 

We also intend to show that if such a \(G\) does not satisfy the above conditions then it is not of full index, but to do so we make use of the below important theorem.

\begin{theorem}[Lang--Steinberg]  \label{LangSteinberg}
  Suppose that \(F\) is a surjective endomorphism of a connected affine algebraic group \(G\) with finitely many fixed points. Then the Lang map \(g \mapsto g^{-1} F(g)\) is surjective on \(G\).
\end{theorem}

\begin{proof}
  This is \cite[Theorem 10.1]{Steinberg}, though the above statement is \cite[Theorem 21.7]{MalleTesterman}.
\end{proof}

\begin{proposition} \label{PSL2NotFullIndex}
  Let \(G\) be an almost simple group with socle \(\PSL_2(q)\) strictly containing \(H \coloneqq \PGL_2(q)\) for \(q = p^a\) with \([G \colon H] = b\). Suppose \(g \sigma \in G \setminus H\) for \(\sigma\) a field automorphism. Then \(b\) divides \(\abs{C_G(g \sigma)}\).
\end{proposition}

\begin{proof}
  Let \(\varphi\) be a field automorphism lying in \(G\) of maximal order. Then \(\gen{\varphi}\) forms a full set of coset representatives for \(H\) in \(G\). We show that for each coset \(H \varphi^i\) of \(H\) in \(G\) (except possibly \(H\) itself) there exists \(h \in H\) such that \(h \varphi^i \in C_G(g \sigma)\), thus \(C_G(g \sigma) H / H = G/H\) and in particular \(C_G(g \sigma)\) has order divisible by \(\abs{G/H} = b\).

  Take a coset representative \(\tau\) for \(H\) in \(G\) where \(\tau\) is a field automorphism. Such a \(\tau\) exists in every coset except for \(H\). We intend to show that we may find \(h\) such that \(g \sigma h \tau = h \tau g \sigma\). Collecting automorphisms on the right, equivalently we have 
  \[g h^{\sigma} \sigma \tau = h g^{\tau} \tau \sigma.\]
  Since \(\tau\) is a field automorphism, we have \(H \gen{\tau} = H \rtimes \gen{\tau}\) and so we may break this apart as \(g h^{\sigma} = h g^{\tau}\) and \(\sigma \tau = \tau \sigma\), noting that without loss of generality since both \(\tau\) and \(\sigma\) are field automorphisms we may choose \(\tau\) to commute with \(\sigma\). It remains to show that we may choose \(h\) to satisfy the former. Rearranging:
  \begin{align*}
    g h^{\sigma} = h g^{\tau}   &\iff h = g h^{\sigma} g^{-\tau}            \\
                        &\iff 1 = h^{-1} g h^{\sigma} g^{-\tau}       \\
                        &\iff 1 = h^{-1} (h^{\sigma})^{g} g g^{-\tau}  \\
                        &\iff g^{\tau}g^{-1} = h^{-1} (h^{\sigma})^{g}.
  \end{align*}
  Now define \(F \colon H \to H\) by \(F(h) = (h^{\sigma})^{g}\) and note that \(F\) is the composition of a Steinberg endomorphism and an inner automorphism, and that the algebraic group \(\PGL_2(\overline{\mathbb{F}_p})\) is connected with \(F\)--fixed points lying in \(H\) and thus we satisfy the hypothesis of the Lang--Steinberg Theorem, guaranteeing that the Lang map \(h \mapsto h^{-1} F(h)\) is surjective on \(H\). Since \(g\), \(\sigma\) and \(\tau\) are fixed, this is sufficient to show that such an \(h\) may be found.
\end{proof}

\begin{theorem}
  Let \(G\) be an almost simple group with socle \(\PSL_2(q)\). Then \(G\) is not of full index if and only if \(q\) is odd, \(\PGL_2(q) < G\) and \(G\) contains a field automorphism of even order, and in this case the only quasi-central prime for \(G\) is 2.
\end{theorem}

\begin{proof}
  By \cref{PSL2FullIndex}, 2 is the only possible quasi-central prime for \(G\) and if the given conditions are not satisfied then \(G\) is of full index. 

  Now suppose that \(q\) is odd, \(\PGL_2(q) < G\) and \(G\) contains a field automorphism of even order. Let \(H = \PGL_2(q)\) and let \(g \in H\). If \(g\) does not have order \(p\) then \(g\) lies in a cyclic group of order \(q \pm 1\) which is abelian of even order, thus the centraliser of \(g\) has even order. If \(g\) has order \(p\), it is conjugate into the prime subfield of \(\mathbb{F}_q\) and thus centralised by some field automorphism of maximal (therefore even) order in \(G\). All other elements of \(G\) may be written in the form \(g \sigma\) for \(g \in H\) and \(\sigma\) a field automorphism of \(H\) and the centralisers of such elements are even by \cref{PSL2NotFullIndex} as the existence of a field automorphism of even order guarantees that \(b\) is even. In particular, 2 is a quasi-central prime for \(G\).
\end{proof}

We conjecture further that for an arbitrary almost simple group if $G$ is not of full index then 2 is the only quasi-central prime.

\begin{conjecture}
  Suppose that \(G\) is a finite almost simple group. Then either \(G\) is full index or \(G\) is not simple and 2 is the only quasi-central prime for \(G\).
\end{conjecture}

  As noted, by \cite[Example 3.1]{C&C}, all non-soluble symmetric groups are of full index and a direct calculation verifies that almost simple groups with sporadic socle are of full index (although it suffices to note that the outer automorphism group of a sporadic simple group
has order dividing 2). Thus if \(G\) is an almost simple group that is not full index we know that the socle \(S\) of \(G\) is a simple group of Lie type. Furthermore, if \(G \leq \Inndiag(S)\) then the centralisers of regular semisimple and regular unipotent elements have coprime orders and so \(G\) is full index.

\bigskip

\noindent \textbf{Declaration.} No AI tool has been used at any point during the writing of this paper.

\noindent Alan R. Camina: School of Mathematics, UEA, Norwich, NR4 7TJ, UK.\\
A.Camina@uea.ac.uk\\[1ex]
Rachel D. Camina: Fitzwilliam College, Cambridge, CB3 0DG, UK.\\
rdc26@cam.ac.uk\\[1ex]
Iris Gilabert: Institut Universitari de Matem\`{a}tica Pura i Aplicada,\\ Universitat Polit\`{e}cnica de Val\`{e}ncia, Val\`{e}ncia, Spain.\\
igilman@posgrado.upv.es\\[1ex]
Mark L. Lewis: Kent State University, Kent, OH 44242, USA.\\
lewis@math.kent.edu\\[1ex]
Jack Saunders: jack-saunders@hotmail.co.uk

\end{document}